\documentclass[11pt,a4paper]{amsart}
\usepackage{amsmath}
\usepackage{amssymb}
\usepackage{mathrsfs}
\usepackage[protrusion=true,expansion=false]{microtype}
\usepackage{url}

\providecommand{\href}[2]{#2}

\newtheorem{theorem}{Theorem}[section]
\newtheorem{claim}[theorem]{Claim}

\newtheorem{lemma}[theorem]{Lemma}

\newtheorem{corollary}[theorem]{Corollary}

\theoremstyle{definition}

\theoremstyle{remark}

\newtheorem{notation}[theorem]{Notation}

\newcommand{\pcf}{\operatorname{pcf}}
\newcommand{\Reg}{\operatorname{Reg}}

\newcommand{\rest}{{\restriction}}

\newcommand{\gb}{{\mathfrak b}}
\newcommand{\gc}{{\mathfrak c}}
\newcommand{\ga}{{\mathfrak a}}

\newcommand{\gd}{\operatorname{cof}}
\newcommand{\cH}{{\mathscr H}}
\newcommand{\cN}{{\mathscr N}}
\newcommand{\cF}{{\mathscr F}}
\newcommand{\cG}{{\mathscr G}}

\newcommand{\cP}{{\mathscr P}}
\newcommand{\cS}{{\mathscr S}}

\newcommand{\cf}{\operatorname{cf}}

\newcommand{\ran}{\operatorname{ran}}
\newcommand{\cl}{\operatorname{cl}}
\newcommand{\acc}{\operatorname{acc}}

\newcommand{\cJ}{{\mathscr J}}
\newcommand{\cT}{{\mathscr T}}
\newcommand{\id}{\operatorname{id}}
\newcommand{\Ult}{\operatorname{Ult}}

\newcommand{\los}{\L o\'s}

\begin{document}

\title{Shelah's bounds at $\aleph_\omega$}
\author{Mohammad Golshani}
\address{School of Mathematics\\
 Institute for Research in Fundamental Sciences (IPM)\\
 P.O. Box: 19395-5746\\
 Tehran-Iran.}
\email{golshani.m@gmail.com}
\urladdr{http://math.ipm.ac.ir/~golshani/}


\begin{abstract}
Assume $2^{\aleph_0}<\aleph_\omega$. We give self-contained proofs of
Shelah's two bounds on $\aleph_\omega^{\aleph_0}$, namely
$ \aleph_\omega^{\aleph_0}<\min\{\aleph_{(2^{\aleph_0})^+},\aleph_{\omega_4}\}.$
We also show that $\aleph_\omega^{\aleph_0}$ is a successor cardinal.
Instead of appealing to the theorems of pcf theory, we work with the
cofinalities of products of regular cardinals ordered point-wise. We also give alternative
forcing arguments for the main combinatorial steps, using generic
ultrapowers.
\end{abstract}

\maketitle
\numberwithin{equation}{section}
\setcounter{section}{-1}

\section{Introduction}
\label{intro}

Silver \cite{Silver} showed that the generalized continuum hypothesis cannot
first fail at a singular cardinal of uncountable cofinality. Galvin and
Hajnal \cite{GH} gave a quantitative result: if $\aleph_\delta$ is a strong
limit cardinal of uncountable cofinality, then
$2^{\aleph_\delta}<\aleph_{(|\delta|^{\cf(\delta)})^+}.$
The situation is quite different at singular cardinals of countable
cofinality. Magidor \cite{Magidor} showed, assuming the consistency of 
suitable large cardinals, that the generalized continuum hypothesis can
first fail at $\aleph_\omega$. Thus one is naturally led to ask how large
$2^{\aleph_\omega}$ can be when $\aleph_\omega$ is a strong limit cardinal.

Building on \cite{Sh:68}, Shelah obtained the first bound below in
\cite[Chapter~XIII]{Sh:b}; see also \cite[Section~8]{Sh:282} for a later
proof in a more general setting. The development of pcf theory
\cite{Sh:282,Sh:g} led to the remarkable improvement that, provided
$2^{\aleph_0}<\aleph_\omega$, the bound on $\aleph_\omega^{\aleph_0}$ can
be chosen independently of the size of the continuum
(see \cite[Section~6]{Sh:400a}). We recall the results in the form in
which we prove them.
\begin{theorem}
\label{thm:main}
Assume $2^{\aleph_0}<\aleph_\omega$. Then
\begin{enumerate}
\item[$(a)$] $\aleph_\omega^{\aleph_0}<\aleph_{(2^{\aleph_0})^+}$.
\item[$(b)$] $\aleph_\omega^{\aleph_0}<\aleph_{\omega_4}$.
\item[$(c)$] $\aleph_\omega^{\aleph_0}$ is a successor cardinal.
\end{enumerate}
\end{theorem}

\begin{notation}\label{notation}
Let $\Reg$ be the class of infinite regular cardinals. For
$\gb\subseteq\Reg$, set $\Pi\gb=\prod_{\kappa\in\gb}\kappa$, ordered
point-wise: $f\leq g$ (respectively $f<g$) iff $f(\kappa)\leq g(\kappa)$
(respectively $f(\kappa)<g(\kappa)$) for all $\kappa\in\gb$. Write
$\gd(P)$ for the cofinality of a poset $P$ and
$\gd(\gb)=\gd(\Pi\gb,\leq)$, with $\gd(\emptyset)=1$.
Set $S^\lambda_\kappa=\{\delta<\lambda:\cf(\delta)=\kappa\}$;
$\acc(C)$ denotes the nonzero accumulation points of a set of ordinals $C$.
\end{notation}

If $\gb$ is a set of regular cardinals with $|\gb|<\min(\gb)$, pcf theory
studies $\pcf(\gb)$, the set of cofinalities of $\Pi\gb/D$ for ultrafilters
$D$ on $\gb$. Its main theorem identifies $\gd(\gb)$ with
$\max\pcf(\gb)$. The theory also provides generators for the associated
ideals and increasing cofinal sequences in the corresponding reduced
products. These are crucial ingredients in the usual proofs of the bounds
(see \cite{BM,Jech92,Sh:400a,AM,Jech}). In our proofs we study $\gd(\gb)$
and the cofinalities of subproducts directly, without using any of these
results. We explain how our arguments are related to the original proofs.

\smallskip
\noindent\emph{The first bound.}
Set $\lambda=\aleph_\omega$, $\gc=2^{\aleph_0}$, and choose $m<\omega$
with $\mu=\aleph_m>\max\{\gc,\aleph_4\}$. We consider the countable set
$\ga=\{\aleph_{m+1},\aleph_{m+2},\dots\}$. Then $|\Pi\ga|=\lambda^{\aleph_0}$.
Instead of recovering the cardinal power from the possible cofinalities
of reduced products, we prove directly that
if $\lambda<\theta\leq\lambda^{\aleph_0}$ and $\theta$ is regular, then
there exists $Y\subseteq\ga$ with $\gd(Y)=\theta$
(Corollary~\ref{cor:interval}).

First, Lemma~\ref{lem:local} shows that given at most $\theta$ functions,
there is a single function $h$ such that for each given function $f$,
$\gd(\{\kappa:f(\kappa)\geq h(\kappa)\})\leq\theta$. This is proved by
choosing a witness to non-cofinality on each subproduct of cofinality
above $\theta$ and taking their point-wise supremum, using
$\gc<\min(\ga)$. If no subproduct has cofinality exactly $\theta$, the
exceptional parts can be handled by smaller cofinal families, giving
fewer than $\theta$ point-wise dominators for the original family.

The second ingredient, Lemma~\ref{lem:reconstruction}, is related to
Shelah's argument in \cite[Section~8]{Sh:282}.
Shelah recovers Skolem hulls from sets cofinal in their intersections with
the relevant successor cardinals. To control the possible hulls he uses
characteristic functions of elementary submodels and cofinal sequences
from reduced products. We retain the reconstruction idea, but use closure
under fixed surjections and their right inverses and choose successive
functions from small families of point-wise dominators. Given an injection
$b:\theta\to{}^\omega\lambda$, we construct for each $\alpha<\theta$ a chain
of closed sets of regular length $\eta$. Any $\eta$ members of the resulting
set $Z_\alpha$ of functions suffice to recover a closed set containing
$\ran(b(\alpha))$. For a subfamily $H$ of the family $\cG$ of all the
functions used, we consider
\[
 S_H=\{\alpha<\theta:|Z_\alpha\cap H|=\eta\}.
\]
Small subfamilies give small sets $S_H$, and $H\mapsto S_H$ commutes
with increasing unions of regular length other than $\eta$. Choosing
$\eta$ appropriately and minimizing the cardinality of $H$ with
$|S_H|=\theta$ gives a contradiction. Taking $\eta=\gc^+$ yields the
first bound by $|\cP(\ga)|=\gc$; we also obtain
$\gd(\ga)=\lambda^{\aleph_0}$ and (c). For the second bound we use the
same argument with $\eta=\aleph_4$.

\smallskip
\noindent\emph{The second bound.}
Shelah's proof of the bound $\aleph_{\omega_4}$, outlined in
\cite[Section~6]{Sh:400a}, uses convexity, localization and representation
to obtain a closure operation on $\omega_4$ incompatible with club
combinatorics. We retain the idea of a contradiction using clubs, but
construct subsets of the countable set $\ga$ directly, establishing only
the cofinality and inclusion properties needed in the final argument.

To see how this is done, assume that
$\lambda^{\aleph_0}\geq\aleph_{\omega_4}$. Set
$\gb=\Reg\cap(\lambda,\aleph_{\omega_4})$. By Lemma~\ref{lem:interval},
for each $\kappa\in\gb$ there is $Y\subseteq\ga$ with $\gd(Y)=\kappa$,
so there is a monotone cofinal map $\pi_\kappa:\Pi\ga\to\kappa$.
Lemma~\ref{lem:transfer} uses these maps to transfer the small exceptional
sets argument from $\Pi\ga$ to products of members of $\gb$. The
exceptional sets are covered by a family of at most $\gc$ sets, and in
Lemma~\ref{lem:single} they are handled by a single set modulo bounded sets. The next step is
to establish the following representation: if $\delta<\omega_4$ has
cofinality $\omega_3$, there is a club $C\subseteq\delta$ above $\omega$
such that
\[
 \gd(\{\aleph_{\xi+1}:\xi\in C\})=\aleph_{\delta+1}.
\]
The proof of Lemma~\ref{lem:club} uses stationary sets and a minimal
upper bound modulo the club filter on a stationary set. The minimality
argument and the ensuing counting contradiction are given directly,
without appealing to the representation theorems of pcf theory.

We obtain the supports by working inside one suitably chosen closed
set $A$. For $\theta\in\gb$, $U_\theta$ consists of the coordinates of
$\ga$ where every closed $N\subseteq A$ with
$\sup(N\cap\theta)=\sup(A\cap\theta)$ must also agree with $A$ in its
supremum. Countable intersections realize exactly these forced
coordinates. The choice of $A$, together with the representation, gives
\[
 \gd(U_\theta)=\theta,\qquad
 \bigcup_{\xi\in C}U_{\aleph_{\xi+1}}\subseteq U_{\aleph_{\delta+1}}
\]
for some club $C\subseteq\delta$, whenever $\cf(\delta)=\omega_3$. See
Lemmas~\ref{lem:forced} and~\ref{lem:continuity}. The sets $U_\theta$ serve
a purpose analogous to that of pcf generators, but we need neither that
they generate the pcf ideals nor a general theorem on the existence of
smooth or transitive sequences of generators.

The final step uses only these two properties. The club recursion on
$\omega_3$ has $\omega_2$ stages, using clubs of order type $\omega_1$
(cf.\ \cite[Lemma~6.21]{BM}). Countability of $\ga$ makes a union of
supports along a club of order type $\omega_1$ stabilize at a bounded
stage, contradicting the choice of indices once the union is contained
in the support at the limit of the $\omega_3$-sequence. Thus
$\aleph_1,\dots,\aleph_4$ enter the argument through
stabilization of countable unions, stabilization of clubs of size
$\aleph_1$, club representation and the recursion on indices,
respectively.

\smallskip
\noindent\emph{Forcing arguments.}
Following Silver, Shelah uses generic ultrapowers associated with normal
filters to obtain bounds at singular cardinals of uncountable cofinality
\cite[Section~7]{Sh:111}. In Section~\ref{sec:forcing} we instead use the
quotient by the ideal of small subsets of a regular cardinal $\tau$.
The generic index is above the images of all ground-model indices below
$\tau$, while the image of a ground-model set of size less than $\tau$
has only standard elements. We use these facts in place of direct
counting and stabilization arguments, with no assumption of precipitousness
or well-foundedness. The forcing proofs share the reconstruction,
transfer and support constructions with the direct proofs; the alternatives
are for the interval lemma, the club representation and the final
stabilization. The direct proofs are given in Sections~\ref{sec:first}
and~\ref{sec:transfer}.

\section{Proof of the first bound}\label{sec:first}
A map $\pi:\Pi\gb\to\theta$ is \emph{monotone cofinal} if $f\leq g$
implies $\pi(f)\leq\pi(g)$ and its range is unbounded in $\theta$.
\begin{lemma}
\label{obs:elementary}
\begin{enumerate}
\item[$(a)$] If $\gb\subseteq\ga\subseteq\Reg$, then
$\gd(\gb)\leq\gd(\ga)$. If $\ga,\gb\subseteq\Reg$, then
$\gd(\ga\cup\gb)=\max\{\gd(\ga),\gd(\gb)\}.$

\item[$(b)$] If $\gd(\gb)=\theta$ is an infinite regular cardinal,
there is a monotone cofinal map from $\Pi\gb$ into $\theta$.
\end{enumerate}
\end{lemma}

\begin{proof}
Clause (a) is clear. For (b), let
$\langle g_\alpha:\alpha<\theta\rangle$ enumerate a cofinal subset of
$\Pi\gb$, and set $\pi(f)=\min\{\alpha<\theta:f\leq g_\alpha\}$.
The map is monotone, and boundedness of its range would yield a cofinal
family of size less than $\theta$.
\end{proof}

Now assume that $\ga\subseteq\Reg$ is
non-empty and countable, and $\gc=2^{\aleph_0}<\min(\ga)$.

\begin{lemma}\label{lem:local}
Assume $\cF\subseteq\Pi\ga$ and $|\cF|\leq\theta$, where $\theta$ is an infinite cardinal. Then there is
$h\in\Pi\ga$ such that
$\gd(\{\kappa\in \ga:f(\kappa)\geq h(\kappa)\})\leq\theta$ for all $f \in \cF$.
\end{lemma}
\begin{proof}
For each $Y\subseteq \ga$ with $\gd(Y)>\theta$ choose $h_Y\in\Pi Y$ not dominated by any member of
$\cF\rest Y$; this is possible as $|\cF|\leq\theta$. Set
\[
 h(\kappa)=\sup\bigl(\{1\}\cup\{h_Y(\kappa)+1:\kappa\in Y,\ \gd(Y)>\theta\}\bigr).
\]
As $\gc<\min(\ga)$,  $h\in\Pi\ga$. If
$f \in \cF$ and $Y=\{\kappa:f(\kappa)\geq h(\kappa)\}$ has $\gd(Y)>\theta$,
then $f\rest Y$ dominates $h_{Y}$, a contradiction.
\end{proof}

The following is motivated by the proof of \cite[Theorem~3.2]{Gilton}.
\begin{corollary}\label{cor:cover}
Assume $\theta>\gc$ is regular and $\theta\notin\{\gd(Y):Y\subseteq \ga\}$. For every
$\cF\subseteq\Pi\ga$ of cardinality at most $\theta$, there is   $\cG\subseteq\Pi\ga$ of
cardinality less than $\theta$ such that for each $f\in\cF$, there is  some $g\in\cG$ with  $f<g$.
\end{corollary}
\begin{proof}
Let $h$ be as in Lemma~\ref{lem:local}, and let $\cJ=\{Y\subseteq \ga:\gd(Y)<\theta\}$. By the choice of $\theta,$
$Y_f=\{\kappa:f(\kappa)\geq h(\kappa)\} \in \cJ$ for every $f\in\cF$. For $Y\in\cJ$ let
 $\cG_Y\subseteq\Pi Y$ be a cofinal family of size $\gd(Y)$, with its functions extended by zero outside $Y$, and
let $\cG=\{\max(h,g)+1:Y\in\cJ,\ g\in\cG_Y\}$.
As $\theta>\gc$ is regular, $|\cG|<\theta$, and $\cG$ is as required.
\end{proof}
From now on, let $\lambda=\aleph_\omega$ and assume $\gc<\lambda$.
Choose $m<\omega$ with $\mu=\aleph_m>\max\{\gc,\aleph_4\}$ and set
$\lambda_n=\aleph_{m+n}$, $\kappa_n=\lambda_n^+$ and
$\ga=\{\kappa_n:n<\omega\}$.
By Hausdorff's formula, $\aleph_j^{\aleph_0}=\max\{\aleph_j,\gc\}$ for
$j<\omega$.
Since $\lambda\leq|\Pi\ga|\leq\lambda^{\aleph_0}$ and
$|\Pi\ga|^{\aleph_0}=\prod_{n<\omega}\kappa_n^{\aleph_0}=|\Pi\ga|$, we have
\begin{equation}\label{eq:size}
 |\Pi\ga|=\lambda^{\aleph_0}.
\end{equation}
Set $\rho=\gd(\ga)>\lambda$: if $\langle f_\alpha:\alpha<\lambda\rangle$
were cofinal, $h(\kappa_n)=\sup_{\alpha<\lambda_n}(f_\alpha(\kappa_n)+1)$
would eventually exceed each $f_\alpha$. For regular $\theta>\lambda$, let
($D_\theta$) assert that for every $\cF\subseteq\Pi\ga$ with
$|\cF|\leq\theta$ there is $\cG\subseteq\Pi\ga$ with $|\cG|<\theta$ such
that each $f\in\cF$ satisfies $f<g$ for some $g\in\cG$.
By Corollary~\ref{cor:cover}, ($D_\theta$) holds if
$\theta\notin\{\gd(Y):Y\subseteq\ga\}$; it also holds if $\rho<\theta$.

For $n<\omega$ and $0<\gamma<\kappa_n$, fix a surjection
$e_{n,\gamma}:\lambda_n\to\gamma$ and a right inverse
$u_{n,\gamma}:\gamma\to\lambda_n$.
For regular cardinals $\theta>\lambda$ and $\omega<\eta\leq\mu$, consider
\begin{equation}\label{eq:gap}
 \cf(\nu)\ne\eta\qquad\text{for every cardinal }\lambda\leq\nu<\theta.
\end{equation}
It holds if $\theta\leq\aleph_\eta$: a successor $\nu\geq\lambda$ is
regular and $\nu>\mu\geq\eta$, while a limit $\nu=\aleph_\alpha<\aleph_\eta$ has
$\cf(\nu)=\cf(\alpha)<\eta$.

The following is motivated by \cite[p.~253]{Sh:282} and \cite[Theorem~5.2]{AM}. Compare also the counting argument in \cite[Lemmas~24.22 and~24.23]{Jech}.

\begin{lemma}\label{lem:reconstruction}
Assume $\theta>\lambda$ is regular and satisfies ($D_\theta$),
and let $\omega<\eta\leq\mu$ be regular. If $b:\theta\to{}^\omega\lambda$
is injective, then there exist a family
$\cG\subseteq\Pi\ga$ of size less than $\theta$ and sets
$S_H\subseteq\theta$, $H\subseteq\cG$, such that:
\begin{enumerate}
\item[$(a)$] $S_{\cG}=\theta$ and $S_H\subseteq S_{H'}$ if $H\subseteq H'$.
\item[$(b)$] If $|H|<\lambda$, then $|S_H|<\lambda$.
\item[$(c)$] If $H=\bigcup_{i<\tau}H_i$, where the $H_i$ form an
increasing sequence and $\tau\ne\eta$ is an infinite regular cardinal,
then $S_H=\bigcup_{i<\tau}S_{H_i}$.
\end{enumerate}
\end{lemma}
\begin{proof}
Let $\cl(X)$ be the closure of $X\subseteq\lambda$ under successor and
$(\gamma,\xi)\mapsto e_{n,\gamma}(\xi)$,
$(\gamma,\zeta)\mapsto u_{n,\gamma}(\zeta)$ ($n<\omega$) on their domains;
$|\cl(X)|\leq\max(|X|,\aleph_0)$. For $|X|\leq\mu$, set
$\chi_X(\kappa)=\sup(X\cap\kappa)$, so $\chi_X\in\Pi\ga$.

\noindent $(\dagger)$ If $\mu\subseteq X\subseteq X'\subseteq\lambda$ are closed
sets of size at most $\mu$ and $\chi_X=\chi_{X'}$, then $X=X'$.
Indeed, suppose $X\cap\aleph_{m+n}=X'\cap\aleph_{m+n}$ and let $\zeta\in
X'\cap\kappa_n$. As $\zeta+1\in X'$ and $\chi_X(\kappa_n)=\chi_{X'}(\kappa_n)$,
there is $\gamma\in X\cap\kappa_n$ above $\zeta$. Then
$u_{n,\gamma}(\zeta)\in X'\cap\aleph_{m+n}\subseteq X$, so
$\zeta=e_{n,\gamma}(u_{n,\gamma}(\zeta))\in X$. As $\aleph_m=\mu\subseteq X$,
induction on $n$ gives $(\dagger)$.

For $\alpha<\theta$, set $X^0_\alpha=\cl(\mu\cup\ran(b(\alpha)))$; take unions at limit stages $\xi<\eta$.
At stage $\xi$, apply ($D_\theta$) to
$\{\chi_{X^\xi_\alpha}:\alpha<\theta\}$ to find a family $\cG_\xi$ of size less than $\theta$ and
$g^\xi_\alpha \in \cG_\xi$ with $\chi_{X^\xi_\alpha}<g^\xi_\alpha$, and set
$X^{\xi+1}_\alpha=\cl(X^\xi_\alpha\cup\ran(g^\xi_\alpha))$.
Since $\eta\leq\mu$, all these sets have size $\mu$, and by closure under
successor, $\chi_{X^\xi_\alpha}<g^\xi_\alpha<\chi_{X^{\xi+1}_\alpha}$.
Let $X_\alpha=\bigcup_{\xi<\eta}X^\xi_\alpha$,
$Z_\alpha=\{g^\xi_\alpha:\xi<\eta\}$ and $\cG=\bigcup_{\xi<\eta}\cG_\xi$.
Then $|\cG|<\theta$ as $\theta>\eta$ is regular, and $|Z_\alpha|=\eta$ as
$g^\xi_\alpha<g^{\xi'}_\alpha$ for $\xi<\xi'<\eta$. If $W\subseteq Z_\alpha$ has
size $\eta$, then $\sup_{g\in W}g=\chi_{X_\alpha}$ as $\eta$ is regular, so
$X'=\cl(\mu\cup\bigcup_{g\in W}\ran(g))\subseteq X_\alpha$ satisfies
$\chi_{X'}=\chi_{X_\alpha}$, and by $(\dagger)$, $X'=X_\alpha\supseteq\ran(b(\alpha))$.

For $H\subseteq\cG$ let $S_H=\{\alpha<\theta:|Z_\alpha\cap H|=\eta\}$; thus
$S_{\cG}=\theta$, and taking $W=Z_\alpha\cap H$ above,
\[
 \alpha\in S_H\quad\Longrightarrow\quad
 \ran(b(\alpha))\subseteq \cl\Bigl(\mu\cup\bigcup_{g\in H}\ran(g)\Bigr).
\]
This proves (a) and (b): for $|H|<\lambda$ the closure on the right has
size $\sigma\in[\mu,\lambda)$; by injectivity of $b$ and Hausdorff's formula,
$|S_H|\leq\sigma^{\aleph_0}=\sigma<\lambda$.
For $(c)$, if $\alpha\in S_H$, then $|Z_\alpha\cap H_i|=\eta$ for some
$i<\tau$: if $\tau<\eta$, by regularity of $\eta$, and if $\eta<\tau$,
because $Z_\alpha\cap H\subseteq H_i$ for some $i$. The reverse inclusion
follows from $(a)$.
\end{proof}

\begin{lemma}\label{lem:interval}
Assume $\lambda<\theta\leq\lambda^{\aleph_0}$ and $\omega<\eta\leq\mu$ are regular
and satisfy \eqref{eq:gap}. Then $\gd(Y)=\theta$ for some $Y\subseteq\ga$.
\end{lemma}
\begin{proof}
Otherwise ($D_\theta$) holds by Corollary~\ref{cor:cover}.
Fix an injection $b:\theta\to{}^\omega\lambda$ and take $\cG$ and the
sets $S_H$ from Lemma~\ref{lem:reconstruction}. Choose $H\subseteq\cG$
of least size such that $|S_H|=\theta$. By (a) and (b),
$\lambda\leq\nu=|H|<\theta$. Write $H=\bigcup_{i<\cf(\nu)}H_i$ with
$H_i$ increasing and $|H_i|<\nu$. By \eqref{eq:gap}, $\cf(\nu)\ne\eta$,
so (c) gives $S_H=\bigcup_{i<\cf(\nu)}S_{H_i}$. As $\theta$ is regular,
$|S_{H_i}|=\theta$ for some $i$, contradicting minimality.
\end{proof}
The proof shows, more generally, that ($D_\theta$) and
\eqref{eq:gap} imply $\lambda^{\aleph_0}<\theta$.

\begin{proof}[Proof of Theorem~\ref{thm:main}(a)]
Let $\eta=\gc^+$, so $\omega<\eta\leq\mu$. If $\lambda^{\aleph_0}\geq\aleph_\eta$, then
\eqref{eq:gap} and Lemma~\ref{lem:interval} realize all $\eta$ successor
cardinals in $(\lambda,\aleph_\eta)$ as $\gd(Y)$ for $Y\subseteq\ga$,
contradicting $|\cP(\ga)|=\gc$.
\end{proof}

\begin{corollary}\label{cor:interval}
For every regular $\theta$ with $\lambda<\theta\leq\lambda^{\aleph_0}$
there is $Y\subseteq\ga$ with $\gd(Y)=\theta$. Moreover,
$\gd(\ga)=\lambda^{\aleph_0}$, and this is a successor cardinal.
\end{corollary}
\begin{proof}
Set $\tau=\lambda^{\aleph_0}$ and $\eta=\gc^+$. By $(a)$,
$\tau<\aleph_\eta$, so \eqref{eq:gap} holds for every regular
$\theta\in(\lambda,\tau]$. The first assertion follows from
Lemma~\ref{lem:interval}. By Lemma~\ref{obs:elementary}(a), every successor
cardinal in $(\lambda,\tau]$ is at most $\rho$, and $\lambda<\rho\leq\tau$ by
\eqref{eq:size}; hence $\rho=\tau$.
If $\tau=\aleph_\alpha$ were a limit cardinal, then as $\alpha<\gc^+$, we would have
$\cf(\tau)=\cf(\alpha)\leq\gc<\min(\ga)$.
Write a cofinal family in $\Pi\ga$ of size $\tau$ as
$\bigcup_{i<\cf(\tau)}\cF_i$, where $|\cF_i|<\tau$. For each $i$ choose
$f_i\in\Pi\ga$ not dominated by any member of $\cF_i$. Then the point-wise
supremum of the $f_i$'s belongs to $\Pi\ga$ but is not dominated by any
member of the cofinal family, a contradiction. This proves $(c)$.
\end{proof}

\section{Proof of the second bound}\label{sec:transfer}
We first transfer Lemma~\ref{lem:local} from $\Pi\ga$ to products of
other regular cardinals.

\begin{lemma}\label{lem:transfer}
Assume that $\gb\subseteq\Reg$ is non-empty, $|\gb|<\min(\ga)$
and $\gc<\min(\gb)$, and that for every $\kappa\in \gb$ there is a monotone cofinal map
$\pi_\kappa:\Pi\ga\to \kappa$. If $\cF\subseteq\Pi\gb$ and $|\cF|\leq\theta$, where $\theta$ is infinite,
then there are $k\in\Pi\gb$ and a family $\cT\subseteq\cP(\gb)$ with $|\cT|\leq\gc$ such that
\begin{enumerate}
\item[$(a)$] $\gd(T)\leq\theta$ for every $T\in\cT$, and
\item[$(b)$] for every $f\in\cF$ there is $T\in\cT$ with
 $\{\kappa\in \gb:f(\kappa)\geq k(\kappa)\}\subseteq T.$
\end{enumerate}
\end{lemma}
\begin{proof}
For $f\in\cF$ and $\kappa\in\gb$ choose $v_\kappa\in\Pi\ga$ with $f(\kappa)\leq\pi_\kappa(v_\kappa)$. As $|\gb|<\min(\ga)$, the point-wise supremum $g_f$ of these $v_\kappa$ belongs to $\Pi\ga$, and $f(\kappa)\leq\pi_\kappa(g_f)$ by monotonicity. By Lemma~\ref{lem:local} applied to $\{g_f:f\in\cF\}$, there is
$h\in\Pi\ga$ such that $\gd(Y_f)\leq\theta$, where $Y_f=\{\kappa:g_f(\kappa)\geq h(\kappa)\}$.

For $Y\subseteq \ga$ with $\gd(Y)\leq\theta$ and  $\kappa\in \gb$, define $ \psi_{Y,\kappa}$ on $\Pi Y$ by
$\psi_{Y,\kappa}(v)=\pi_\kappa\bigl(v\cup(h\rest(\ga\setminus Y))\bigr)$,
and let $\gb_Y=\{\kappa\in \gb:\psi_{Y,\kappa}\text{ is cofinal in }\kappa\}$. By the same point-wise supremum argument, the maps $\psi_{Y,\kappa}$, $\kappa\in\gb_Y$,
combine into a monotone
cofinal map from $\Pi Y$ into $\Pi\gb_Y$; hence
$\gd(\gb_Y)\leq \gd(Y)\leq\theta.$
For $\kappa\in\gb\setminus \gb_Y$ let $k_Y(\kappa)<\kappa$ strictly bound the range of $\psi_{Y,\kappa}$. Set
\[
 k(\kappa)=\sup\bigl(\{0\}\cup\{k_Y(\kappa):\gd(Y)\leq\theta,\ \kappa\notin \gb_Y\}\bigr)
\]
and $\cT=\{\gb_Y:Y\subseteq \ga,\ \gd(Y)\leq\theta\}$.
Then $k\in\Pi\gb$,
$|\cT| \leq \gc$, and $(a)$ holds. For $(b)$,
let $f\in\cF$ and $Y=Y_f$. If
$\kappa\notin \gb_Y$, then by monotonicity,
$f(\kappa)\leq\pi_\kappa(g_f)\leq\psi_{Y,\kappa}(g_f\rest Y)<k_Y(\kappa)\leq k(\kappa)$.
Thus $\{\kappa:f(\kappa)\geq k(\kappa)\}\subseteq \gb_Y$.
\end{proof}

Now suppose $\lambda^{\aleph_0}\geq\aleph_{\omega_4}$ and set
$\gb=\Reg\cap(\lambda,\aleph_{\omega_4})$. As $\aleph_4<\mu$ and
\eqref{eq:gap} holds for $\eta=\aleph_4$ and every $\theta\in\gb$,
Lemma~\ref{lem:interval} gives
\begin{equation}\tag{$R$}\label{eq:realization}
 \text{For every }\theta\in\gb\text{ there is }Y\subseteq\ga
 \text{ with }\gd(Y)=\theta.
\end{equation}
Under \eqref{eq:realization}, restriction to $Y$ followed by the map of
Lemma~\ref{obs:elementary}(b) gives monotone cofinal maps
$\pi_\theta:\Pi\ga\to\theta$ for $\theta\in\gb$. As
$|\gb|=\aleph_4<\min(\ga)$, Lemma~\ref{lem:transfer} applies to every
non-empty subset of $\gb$. We will refute \eqref{eq:realization}.

Fix $\delta<\omega_4$ with $\cf(\delta)=\omega_3$ and a strictly increasing
continuous sequence $\langle\xi_i:i<\omega_3\rangle$ cofinal in $\delta$,
with $\xi_0>\omega$. Set $\nu=\aleph_\delta$, $\theta=\nu^+$,
$\nu_i=\aleph_{\xi_i}$,
$P=\prod_{i<\omega_3}\nu_i^+$ and
$\gd_T=\gd(\{\nu_i^+:i\in T\})$ for $T\subseteq\omega_3$.
Here \emph{eventually} means outside a bounded subset of $\omega_3$.
Lemma~\ref{lem:transfer} applies to $\{\nu_i^+:i<\omega_3\}\subseteq\gb$,
which we identify with $\omega_3$.
For $\langle u_\zeta:\zeta<\nu\rangle$ in $P$, the function
$i\mapsto\sup_{\zeta<\nu_i}(u_\zeta(i)+1)$ is in $P$ and eventually
exceeds each $u_\zeta$. Thus, extending functions by zero,
$\gd_T\geq\theta$ for every unbounded $T\subseteq\omega_3$.

\begin{lemma}\label{lem:single}
\leavevmode
\begin{enumerate}
\item[$(a)$] If $\cF\subseteq P$ and  $|\cF| \leq \theta$, then there are $h\in P$ and
$T\subseteq\omega_3$ with $\gd_T\leq\theta$ such that for every $f\in\cF$,  $f(i)<h(i)$ eventually
on $\omega_3\setminus T$.
\item[$(b)$] If $\cS$ is a family of at most $\theta$  subsets of $\omega_3$ and $\gd_S\leq\theta$ for
every $S\in\cS$, then there is $T\subseteq\omega_3$ with $\gd_T\leq\theta$ such that $S\setminus T$
is bounded for every $S\in\cS$.
\end{enumerate}
\end{lemma}
\begin{proof}
$(b)$ We may assume that $\cS\neq\emptyset$. For each $S\in\cS$
take a cofinal family in
$\prod_{i\in S}\nu_i^+$ of size at most $\theta$, extend its functions
by zero on $\omega_3\setminus S$, and let $\langle w_\alpha:\alpha<\theta\rangle$ enumerate the union of these families. For $\alpha<\theta$ choose $v_\alpha\in P$ eventually strictly
above every $w_\beta$ with $\beta\leq\alpha$. By
Lemma~\ref{lem:transfer} applied to $\{v_\alpha:\alpha<\theta\}$, there are $k\in P$ and a family $\cT$ of size at most $\gc$ such that
$\gd_{T'}\leq\theta$ for $T'\in\cT$, and for each $\alpha<\theta$ there is $T_\alpha\in\cT$ with $\{i:v_\alpha(i)\geq k(i)\}\subseteq T_\alpha$.
As $\theta>\gc$ is regular, there is $T\in\cT$ such that $T_\alpha=T$ for unboundedly many $\alpha<\theta$.
Given $S\in\cS$, choose $\beta<\theta$ with $k\rest S\leq w_{\beta}\rest S$ and $\alpha\geq\beta$ with $T_\alpha=T$. Eventually on $S$ we have
$k(i)\leq w_\beta(i)<v_\alpha(i)$, and hence $i\in T_\alpha=T$. Thus $S\setminus T$ is bounded.

$(a)$ Apply Lemma~\ref{lem:transfer} to $\cF$ to obtain $h\in P$ and a family $\cT$, and apply $(b)$ to $\cT$ to obtain $T$.
If $f\in\cF$, then $\{i:f(i)\geq h(i)\}\subseteq S$ for some $S\in\cT$, and $S\setminus T$ is bounded.
\end{proof}

\begin{lemma}\label{lem:clubsetup}
Suppose that no club $D\subseteq\omega_3$ satisfies $\gd_D=\theta$.
There are sets $H_{\beta,j}$, $\beta<\theta$, $j<\omega_3$, with
$\beta=\bigcup_{j<\omega_3}H_{\beta,j}$ and $|H_{\beta,j}|\leq\nu_j$;
functions $\langle f_\alpha:\alpha<\theta\rangle$ in $P$; a regular
$\omega_3<\gamma<\theta$; and sequences
$\langle\alpha_\zeta,\beta_\zeta,S_\zeta,r_\zeta:\zeta<\gamma\rangle$
and $\langle R_i:i<\omega_3\rangle$ such that, writing
$\cH=\{H_{\beta,j}:\beta<\theta,\ j<\omega_3\}$,
\begin{enumerate}
\item[$(a)$] $\alpha_\zeta<\beta_\zeta<\alpha_\sigma$ for $\zeta<\sigma<\gamma$,
and each $S_\zeta\subseteq\omega_3$ is stationary;
\item[$(b)$] for $i\in S_\zeta$, $r_\zeta(i)\in R_i$, $|R_i|<\gamma$ and
$f_{\alpha_\zeta}(i)\leq r_\zeta(i)<f_{\beta_\zeta}(i)$;
\item[$(c)$] for $H\in\cH$, eventually on $S_\zeta$,
$\sup_{\tau\in H\cap\alpha_\zeta}f_\tau(i)<f_{\alpha_\zeta}(i)$.
\end{enumerate}
\end{lemma}
\begin{proof}
Choose the sets $H_{\beta,j}$ as stated; this is possible since
$|\beta|\leq\nu=\sup_{j<\omega_3}\nu_j$. Recursively, for
$\alpha<\theta$ and $H\in\cH$ let $g_{\alpha,H}(i)$ be
$\sup_{\tau\in H\cap\alpha}f_\tau(i)$ if this is below $\nu_i^+$, and zero
otherwise. Apply Lemma~\ref{lem:single}(a) to these functions to obtain
$f_\alpha$ and $T_\alpha$. Apply it again to $\{f_\alpha:\alpha<\theta\}$
to obtain $h_0,T_*$, and Lemma~\ref{lem:single}(b) to obtain $T$ of
$\gd_T\leq\theta$ containing all the $T_\alpha$ and $T_*$ modulo bounded sets.
Set $S=\omega_3\setminus T$. Since each $|H|<\nu_i^+$ for all large $i$,
for every $\alpha<\theta$ and $H\in\cH$, eventually on $S$,
\begin{equation}\label{eq:H}
 \sup_{\tau\in H\cap\alpha}f_\tau(i)<f_\alpha(i)<h_0(i).
\end{equation}
In particular $f_\tau(i)<f_\alpha(i)$ eventually on $S$ for $\tau<\alpha$.
The set $S$ is stationary, as otherwise $T$ contains a club $D$ and
$\theta\leq\gd_D\leq\gd_T\leq\theta$.

Call $h\in P$ an upper bound if for each $\alpha<\theta$,
$f_\alpha(i)<h(i)$ on $S\cap D_\alpha$ for some club $D_\alpha$.
By \eqref{eq:H}, $h_0$ is an upper bound. Choose an upper bound $h$
which is minimal: no upper bound $h'$ satisfies $h'(i)<h(i)$ for all
$i\in S\cap D$, for some club $D$. Such a bound exists: otherwise a decreasing sequence of upper bounds
of length $\omega$ yields a decreasing sequence of ordinals at a point
of $S$ in the intersection of the witnessing clubs.

For $h(i)>0$ let $R_i$ be a cofinal subset of $h(i)$ of least size,
using the predecessor singleton if $h(i)$ is a successor, and let
$R_i=\emptyset$ if $h(i)=0$. At nonzero limit $i$, if $h(i)>0$, then
$|R_i|<\nu_i$ since $\nu_i=\sup_{j<i}\nu_j$ is singular.
For $\alpha<\theta$, set $r_\alpha'(i)=\min(R_i\setminus f_\alpha(i))$
if $f_\alpha(i)<h(i)$, and zero otherwise. On $S\cap D_\alpha$ this is
strictly below $h(i)$; hence, by minimality, $r_\alpha'$ is not an upper bound. Thus
$\{i\in S:f_\varepsilon(i)\geq r_\alpha'(i)\}$ is stationary for some
$\varepsilon<\theta$. Choose $\beta(\alpha)>\max\{\alpha,\varepsilon\}$
below $\theta$. By \eqref{eq:H}, on a stationary set of nonzero limit
ordinals in $S\cap D_\alpha$ we have
$f_\alpha(i)\leq r_\alpha'(i)<f_{\beta(\alpha)}(i)$ and
$r_\alpha'(i)\in R_i$. By Fodor's lemma, shrink this to a stationary
set $S'_\alpha$ on which $|R_i|<\nu_{j(\alpha)}$ for a fixed
$j(\alpha)<\omega_3$. There are $j<\omega_3$ and an unbounded
$A\subseteq\theta$ with $j(\alpha)=j$ for $\alpha\in A$.

Let $\gamma=\nu_j^+$ and choose $\alpha_\zeta\in A$ recursively for
$\zeta<\gamma$ above all earlier $\beta_\sigma=\beta(\alpha_\sigma)$.
Set $S_\zeta=S'_{\alpha_\zeta}$ and $r_\zeta=r'_{\alpha_\zeta}$.
The conclusion follows from the construction and \eqref{eq:H}.
\end{proof}

\begin{lemma}\label{lem:club}
There is a club $C\subseteq\delta\setminus(\omega+1)$ such that
$\gd(\{\aleph_{\xi+1}:\xi\in C\})=\aleph_{\delta+1}$.
\end{lemma}
\begin{proof}
If $D\subseteq\omega_3$ is a club with $\gd_D=\theta$, then
$C=\{\xi_i:i\in D\}$ is as required. Suppose there is no such $D$, and take the
data of Lemma~\ref{lem:clubsetup}. Fix $\beta^*<\theta$ above all
$\beta_\zeta$, $\zeta<\gamma$. Since $\gamma$ is regular and
$\omega_3<\gamma$, there are $H=H_{\beta^*,\ell}$ and $J\subseteq\gamma$
of size $\gamma$ such that $\beta_\zeta\in H$ for $\zeta\in J$.
For each such $\zeta$, choose $i_\zeta\in S_\zeta$ satisfying (c).
For some $i<\omega_3$ the set $X=\{\zeta\in J:i_\zeta=i\}$ has size
$\gamma$. If $\zeta<\sigma$ belong to $X$, then
$\beta_\zeta\in H\cap\alpha_\sigma$ and
\[
 r_\zeta(i)<f_{\beta_\zeta}(i)<f_{\alpha_\sigma}(i)\leq r_\sigma(i).
\]
This contradicts $|R_i|<\gamma$, as all these $r_\zeta(i)$ belong to $R_i$.
\end{proof}

\subsection{The supports}\label{subsec:supports}
For each $Y\subseteq\ga$ with $\gd(Y)=\theta\in\gb$, fix a monotone
cofinal map $\pi_Y:\Pi Y\to\theta$ and, for $\alpha<\theta$, a function
$v^Y_\alpha\in\Pi Y$ with $\alpha\leq\pi_Y(v^Y_\alpha)$.
For each $\delta\in S^{\omega_4}_{\omega_3}$, fix a club $C_\delta$ as
in Lemma~\ref{lem:club}, set $\theta_\delta=\aleph_{\delta+1}$ and
$Y_\delta=\{\aleph_{\xi+1}:\xi\in C_\delta\}$, and fix a cofinal family
$\langle g^\delta_\alpha:\alpha<\theta_\delta\rangle$ in $\Pi Y_\delta$.
For each $\alpha<\theta_\delta$ choose $h^\delta_\alpha\in\Pi Y_\delta$
eventually strictly above all $g^\delta_\beta$, $\beta\leq\alpha$;
this is possible by a diagonal argument.

Call $A\subseteq\aleph_{\omega_4}$ closed if $\mu\subseteq A$, it is closed
under successor and countable suprema, and:
\begin{enumerate}
\item[$(i)$] if $f\in\Pi Y$, where $Y\subseteq\ga$ and $\gd(Y)\in\gb$, and
$\ran(f)\subseteq A$, then $\pi_Y(f)\in A$;
\item[$(ii)$] if $\alpha\in A\cap\gd(Y)$ for such a $Y$, then
$\ran(v^Y_\alpha)\subseteq A$;
\item[$(iii)$] if $\delta\in S^{\omega_4}_{\omega_3}$ and
$\alpha\in A\cap\theta_\delta$, then $\ran(h^\delta_\alpha)\subseteq A$.
\end{enumerate}
Intersections of closed sets are closed; write $K(X)$ for the least closed
set containing $X$. If $|X|\leq\mu$, then $|K(X)|=\mu$: iterate the closure
operations $\omega_1$ times, adding at most $\mu$ ordinals at each stage
since $\mu^{\aleph_0}=\mu$, $\gc<\mu$, $|Y_\delta|=\aleph_3$ and $|\gb|=\aleph_4<\mu$.
The union is closed by $\cf(\omega_1)>\omega$.
For a set $A\subseteq\aleph_{\omega_4}$ of size at most $\mu$ and $\kappa\in\ga\cup\gb$ write
$\chi_A(\kappa)=\sup(A\cap\kappa)<\kappa$.

For each $\zeta<\aleph_{\omega_4}$ of cofinality $\omega_1$ fix any club
$c_\zeta\subseteq\zeta$ of order type $\omega_1$, and set
$p_\zeta=\chi_{K(c_\zeta)}\rest\ga$; otherwise let $p_\zeta$ be zero.
By Lemma~\ref{lem:local}, for each $\theta\in\gb$ choose $q_\theta\in\Pi\ga$
such that for $\zeta<\theta$,
\begin{equation}\label{eq:q}
 \gd(\{\kappa\in\ga:p_\zeta(\kappa)\geq q_\theta(\kappa)\})\leq\theta.
\end{equation}
Construct an increasing sequence $\langle A_i:i<\omega_1\rangle$ of
closed sets of size $\mu$ as follows. Include all $\ran(q_\theta)$ in
$A_0$. Include $\chi_{A_i}(\kappa)+1$ in $A_{i+1}$ for every
$\kappa\in\ga\cup\gb$, and for each $\delta\in S^{\omega_4}_{\omega_3}$
include in $A_{i+1}$ an ordinal $\beta_{\delta,i}<\theta_\delta$ with
\begin{equation}\label{eq:g}
 \chi_{A_i}\rest Y_\delta\leq g^\delta_{\beta_{\delta,i}}.
\end{equation}
At successor stages use $K$ on the preceding set together with the
required ordinals, and at limit stages use $K$ on the union. Set
$A=\bigcup_{i<\omega_1}A_i$,
and $t(\kappa)=\chi_A(\kappa)$. Then $A$ is closed, $|A|=\mu$, and
$\cf(t(\kappa))=\omega_1$ for every $\kappa\in\ga\cup\gb$.

For $\theta\in\gb$ let $\cN_\theta$ be the family of closed
$N\subseteq A$ with $\chi_N(\theta)=t(\theta)$, and define
\[
 U_\theta=\{\kappa\in\ga:\chi_N(\kappa)=t(\kappa)
                            \text{ for every }N\in\cN_\theta\}.
\]
Clearly $A\in\cN_\theta$.

\begin{lemma}\label{lem:forced}
There is $N_\theta\in\cN_\theta$ with
$U_\theta=\{\kappa\in\ga:\chi_{N_\theta}(\kappa)=t(\kappa)\}$.
Moreover, $\gd(U_\theta)=\theta$.
\end{lemma}
\begin{proof}
For each $\kappa\in\ga\setminus U_\theta$ choose $N^\kappa\in\cN_\theta$
with $\chi_{N^\kappa}(\kappa)<t(\kappa)$. Set
$N_\theta=A\cap\bigcap_{\kappa\in\ga\setminus U_\theta}N^\kappa$.
The set $N_\theta$ is closed. For each $N\in\cN_\theta$, the set
$N\cap\theta$ is cofinal in $t(\theta)$, which has cofinality $\omega_1$, and is
closed under countable suprema; so it contains a club in $t(\theta)$ of order type $\omega_1$. Since countably many such clubs have club intersection in
$t(\theta)$, $\chi_{N_\theta}(\theta)=t(\theta)$. This proves the first assertion.

As above, take a club $E$ in $t(\theta)$ with $E\subseteq A$, and set $D=E\cap c_{t(\theta)}$.
Then $D$ is club in $t(\theta)$, and $K(D)\subseteq A$ belongs to
$\cN_\theta$. Thus, for $\kappa\in U_\theta$,
\[
 q_\theta(\kappa)<t(\kappa)=\chi_{K(D)}(\kappa)
                      \leq p_{t(\theta)}(\kappa).
\]
By \eqref{eq:q}, $\gd(U_\theta)\leq\theta$.
For the reverse inequality choose $Y\subseteq\ga$ with $\gd(Y)=\theta$
and set $Z=Y\setminus U_\theta$. If $\gd(Z)=\theta$, choose
$f\in\Pi Z$ with $\ran(f)\subseteq A$ and
$\chi_{N_\theta}\rest Z<f$. By (i), $\pi_Z(f)<t(\theta)$. But (ii)
gives $v^Z_\alpha<f$ for each $\alpha\in N_\theta\cap\theta$, so
$\alpha\leq\pi_Z(v^Z_\alpha)\leq\pi_Z(f)$. Taking suprema gives a
contradiction. Thus $\gd(Z)<\theta$, and by
Lemma~\ref{obs:elementary}(a), $\gd(U_\theta)\geq\gd(Y\cap U_\theta)=\theta$.
\end{proof}

\begin{lemma}\label{lem:continuity}
If $\delta\in S^{\omega_4}_{\omega_3}$, there is a club
$C\subseteq\delta\setminus(\omega+1)$ such that
$\bigcup_{\xi\in C}U_{\aleph_{\xi+1}}\subseteq U_{\aleph_{\delta+1}}$.
\end{lemma}
\begin{proof}
Let $Y=Y_\delta$, $\theta=\theta_\delta$ and $N=N_\theta$. If
$\chi_N(\kappa)<t(\kappa)$ for unboundedly many $\kappa\in Y$, then for
some $i<\omega_1$, $\chi_N(\kappa)<\chi_{A_i}(\kappa)$ for unboundedly
many $\kappa\in Y$, since $\cf(\delta)=\omega_3>\omega_1$.
By \eqref{eq:g} choose $\beta\in A\cap\theta$ with
$\chi_{A_i}\rest Y\leq g^\delta_\beta$, and choose $\alpha\in N\cap\theta$
above $\beta$. By (iii), $\ran(h^\delta_\alpha)\subseteq N$, so
eventually on $Y$,
\[
 \chi_{A_i}(\kappa)\leq g^\delta_\beta(\kappa)
 <h^\delta_\alpha(\kappa)<\chi_N(\kappa),
\]
a contradiction. Hence on a tail $C$ of $C_\delta$,
$\chi_N(\aleph_{\xi+1})=t(\aleph_{\xi+1})$ for $\xi\in C$. For such
$\xi$, $N\in\cN_{\aleph_{\xi+1}}$, so by the definition of $U_{\aleph_{\xi+1}}$
and Lemma~\ref{lem:forced}, $U_{\aleph_{\xi+1}}\subseteq\{\kappa\in\ga:\chi_N(\kappa)=t(\kappa)\}=U_\theta$.
\end{proof}

\subsection{The final contradiction}
Write $V_\xi=U_{\aleph_{\xi+1}}$, $\omega\leq\xi<\omega_4$. By
Lemmas~\ref{lem:forced} and~\ref{lem:continuity},
\begin{equation}\label{eq:V}
 \gd(V_\xi)=\aleph_{\xi+1},\quad
 \text{and if }\cf(\delta)=\omega_3,\text{ then }V_\xi\subseteq V_\delta
 \text{ on a club of }\delta.
\end{equation}
For each
$\alpha\in S^{\omega_3}_{\omega_1}$ fix a club $B_\alpha\subseteq\alpha$
of order type $\omega_1$. Recursively for $\zeta<\omega_2$ let
$D_\zeta=\bigcap_{\tau<\zeta}E_\tau$ (with $D_0=\omega_3$), and construct
a strictly increasing continuous sequence
$\langle\delta_i^\zeta:i<\omega_3\rangle$ below $\omega_4$, starting above
$\omega$. Having chosen $\delta_k^\zeta$ for $k\leq i$, choose $\delta_{i+1}^\zeta>\delta_i^\zeta$ so
large that for every $\alpha\in S^{\omega_3}_{\omega_1}$,
\begin{equation}\label{eq:recursion}
 \gd\Bigl(\bigcup_{k\in B_\alpha\cap D_\zeta\cap(i+1)}V_{\delta_k^\zeta}\Bigr)
 =\aleph_\tau,\quad \tau<\omega_4
 \quad\Longrightarrow\quad \tau<\delta_{i+1}^\zeta.
\end{equation}
There are only $\aleph_3$ relevant sets, and $\omega_4$ is regular,
so the choice is possible. Set $\delta^\zeta=\sup_{i<\omega_3}\delta_i^\zeta$;
by \eqref{eq:V} and continuity, choose a club $E_\zeta\subseteq\omega_3$ such that
\begin{equation}\label{eq:E}
 i\in E_\zeta\quad\Longrightarrow\quad V_{\delta_i^\zeta}\subseteq V_{\delta^\zeta}.
\end{equation}
The following is common to both proofs.

\begin{claim}\label{cl:final}
For no $\zeta<\omega_2$ and $\alpha\in S^{\omega_3}_{\omega_1}$ is
$b=B_\alpha\cap D_\zeta$ cofinal in $\alpha$ and contained in $E_\zeta$.
\end{claim}
\begin{proof}
Otherwise write $\delta_i=\delta_i^\zeta$, $\delta=\delta^\zeta$ and
$W=\bigcup_{k\in b}V_{\delta_k}$. As $W\subseteq\ga$ is countable and
$\cf(\alpha)=\omega_1$, for some $i<\alpha$,
$W=\bigcup_{k\in b\cap(i+1)}V_{\delta_k}$. By \eqref{eq:V} and \eqref{eq:E},
\[
 \aleph_{\delta_\alpha}=\sup_{k\in b}\aleph_{\delta_k+1}
 \leq\gd(W)\leq\gd(V_\delta)=\aleph_{\delta+1}.
\]
Writing $\gd(W)=\aleph_\tau$ we have $\delta_\alpha\leq\tau<\omega_4$,
whereas \eqref{eq:recursion} gives $\tau<\delta_{i+1}<\delta_\alpha$.
\end{proof}

Set $D_*=\bigcap_{\zeta<\omega_2}E_\zeta$, a club in $\omega_3$, and
choose $\alpha\in S^{\omega_3}_{\omega_1}\cap\acc(D_*)$. Then
$B_\alpha\cap D_*$ is club in $\alpha$.

\begin{proof}[Proof of Theorem~\ref{thm:main}(b)]
As $|B_\alpha|=\aleph_1<\aleph_2$, choose $\zeta<\omega_2$ with
$b=B_\alpha\cap D_\zeta=B_\alpha\cap D_*\subseteq E_\zeta$ by bounding,
for each $i\in B_\alpha\setminus D_*$, the first stage omitting $i$
(cf.\ \cite[Lemma~6.21]{BM}). This contradicts Claim~\ref{cl:final}.
\end{proof}

\section{Forcing proofs of the bounds}\label{sec:forcing}

\subsection{The quotient forcing}
Let $\tau$ be an uncountable regular cardinal in $V$ and force with
\[
 \mathbb P_\tau=(\cP(\tau)/[\tau]^{<\tau})^+,
\]
ordered by inclusion modulo $[\tau]^{<\tau}$. Let $G$ be the generic
ultrafilter on $\cP(\tau)^V$ and in $V[G]$ let
\[
 j:H(\chi)^V\longrightarrow M=\Ult(H(\chi)^V,G),\qquad
 \varepsilon=[\id_\tau]_G.
\]
Take $\chi$ regular large enough that the ground-model statements below
hold in $H(\chi)$. By \los's theorem (choosing witnesses coordinatewise
in $V$), $j$ is elementary. Write $\in^M$ for membership in $M$; all
comparisons in $M$ are internal, with no well-foundedness assumption.

\begin{lemma}\label{lem:diagonal}
If $X\in H(\chi)^V$ and $|X|^V<\tau$, then the elements of $j(X)$ in
$M$ are exactly $j(x)$ for $x\in X$. Also
$M\models j(\alpha)<\varepsilon<j(\tau)$ for every $\alpha<\tau$.
\end{lemma}
\begin{proof}
A representative of an element of $j(X)$ can be taken to be a ground
function $t:\tau\to X$, modifying it off a member of $G$ if needed. For every positive $p\subseteq\tau$,
some fibre of $t$ meets $p$ in $\tau$ points, by the ground regularity
of $\tau$. Thus it is dense to decide $[t]_G=j(x)$ for some $x\in X$.
The inequalities follow from the fact that every ground tail of $\tau$
belongs to $G$.
\end{proof}

In particular, $\varepsilon\notin^M j(B)$ for ground $B\in[\tau]^{<\tau}$.

\subsection{The interval lemma and the first bound}
\begin{proof}[Forcing proof of Lemma~\ref{lem:interval}]
Suppose otherwise. By Corollary~\ref{cor:cover}, ($D_\theta$)
holds. Fix an injection $b:\theta\to{}^\omega\lambda$ and apply
Lemma~\ref{lem:reconstruction} to obtain $\cG$ and the sets $S_H$.
Force with $\mathbb P_\theta$.
In $V[G]$ choose a ground $H\subseteq\cG$ of least ground cardinality
such that $\varepsilon\in^M j(S_H)$; $\cG$ qualifies by (a).
By (b) and Lemma~\ref{lem:diagonal}, $|H|^V\geq\lambda$.
Write $H=\bigcup_{i<\sigma}H_i$ in $V$, with $\sigma=\cf^V(|H|^V)$,
$H_i$ increasing and $|H_i|^V<|H|^V$. By \eqref{eq:gap},
$\sigma\ne\eta$, so (c) gives $S_H=\bigcup_{i<\sigma}S_{H_i}$.
By elementarity and $\sigma<\theta$, Lemma~\ref{lem:diagonal} ensures
that the index of a set containing $\varepsilon$ in the image of this
union is $j(i)$ for some ground $i<\sigma$. Thus
$\varepsilon\in^M j(S_{H_i})$, contradicting minimality.
\end{proof}

Taking $\eta=\gc^+$, the counting argument for Theorem~\ref{thm:main}(a)
and Corollary~\ref{cor:interval} give (a) and (c).

\subsection{The uniform bound}
Suppose that $\lambda^{\aleph_0}\geq\aleph_{\omega_4}$. The forcing
proof of Lemma~\ref{lem:interval} with $\eta=\aleph_4$ gives
\eqref{eq:realization}. Thus Lemmas~\ref{lem:transfer} and~\ref{lem:single} apply.

\begin{proof}[Forcing proof of Lemma~\ref{lem:club}]
Suppose the lemma fails. Then no club $D\subseteq\omega_3$ has $\gd_D=\theta$, so we may take the data of Lemma~\ref{lem:clubsetup},
and fix $\beta^*<\theta$ above all $\beta_\zeta$, $\zeta<\gamma$. Force
with $\mathbb P_\gamma$, with $j$ and $\varepsilon$ as above. Write
$\vec f=\langle f_\alpha:\alpha<\theta\rangle$, and let $\vec\alpha,\vec\beta,\vec S,\vec r$
denote the sequences of length $\gamma$ from Lemma~\ref{lem:clubsetup}.
In $M$ set
$\bar\alpha=j(\vec\alpha)(\varepsilon)$,
$\bar\beta=j(\vec\beta)(\varepsilon)$,
$\bar S=j(\vec S)(\varepsilon)$ and $\bar r=j(\vec r)(\varepsilon)$.
Since $\bar\beta<j(\beta^*)$ and $\omega_3<\gamma$, some ground
$H=H_{\beta^*,\ell}$ satisfies $\bar\beta\in^M j(H)$.
Since $\bar S$ is stationary in $M$, (b) and (c) of Lemma~\ref{lem:clubsetup}
(applied in $M$ to $j(H)$) give $i\in^M\bar S$ with
\[
 \sup_{\tau\in j(H)\cap\bar\alpha}j(\vec f)(\tau)(i)
       <j(\vec f)(\bar\alpha)(i)\leq\bar r(i).
\]
By Lemma~\ref{lem:diagonal}, $i=j(i_0)$ for some $i_0<\omega_3$.
By (b) and elementarity, $\bar r(i)\in^M j(R_{i_0})$ and
$|R_{i_0}|<\gamma$ in $V$. Hence $\bar r(i)=j(r)$ for some
$r\in R_{i_0}$. By \los's theorem, the ground set
\[
 \{\zeta<\gamma:\beta_\zeta\in H,\ i_0\in S_\zeta,\ r_\zeta(i_0)=r\}
\]
belongs to $G$. Choose $\zeta$ in it.
Since $j(\zeta)<\varepsilon$, (a) gives
$j(\beta_\zeta)\in^M j(H)\cap\bar\alpha$. Thus in $M$,
\[
 j(r)<j(\vec f)(j(\beta_\zeta))(i)
     <j(\vec f)(\bar\alpha)(i)\leq\bar r(i)=j(r),
\]
a contradiction. This proves the club representation.
\end{proof}

Lemmas~\ref{lem:forced} and~\ref{lem:continuity} now yield \eqref{eq:V};
carry out the same ordinal recursion.

\begin{proof}[Forcing proof of Theorem~\ref{thm:main}(b)]
Take the recursion, Claim~\ref{cl:final}, and $D_*,\alpha$ from
Section~\ref{sec:transfer}. Force with
$\mathbb P_{\omega_2}$ and let $j,\varepsilon$ be as in
Lemma~\ref{lem:diagonal}. Set $B=B_\alpha$,
$D^\star=j(\vec D)(\varepsilon)$ and $E^\star=j(\vec E)(\varepsilon)$, where
$\vec D=\langle D_\zeta:\zeta<\omega_2\rangle$ and
$\vec E=\langle E_\zeta:\zeta<\omega_2\rangle$.
Every element of $j(B)$ is standard since $|B|=\aleph_1<\aleph_2$.
For $i\in B\setminus D_*$, $i\notin D_\zeta$ for all $\zeta$ in a tail of
$\omega_2$, which belongs to $G$; hence $j(i)\notin^M D^\star$.
For $i\in B\cap D_*$, $j(i)\in^M D^\star$. Thus, in $M$,
\[
 j(B)\cap D^\star=j(B\cap D_*)\subseteq E^\star.
\]
The set $j(B\cap D_*)$ is internally club in
$j(\alpha)$. But Claim~\ref{cl:final}, applied in $M$ at $\varepsilon$
and $j(\alpha)$, forbids this, a contradiction.
\end{proof}

\medskip
\noindent\textbf{AI Declaration.} The results of this paper were obtained through an extended dialogue between the author and ChatGPT 6, involving an exchange of ideas and repeated discussions and refinements of the arguments. The author takes full responsibility for the mathematical
content of the paper.


\begin{thebibliography}{Sh:68}

\bibitem{AM}
Uri Abraham and Menachem Magidor,
\emph{Cardinal arithmetic}, in M.~Foreman and A.~Kanamori (eds.),
\emph{Handbook of Set Theory}, Springer, Dordrecht, 2010,
pp.~1149--1227.

\bibitem{BM}
Maxim R. Burke and Menachem Magidor,
\emph{Shelah's pcf theory and its applications},
Ann. Pure Appl. Logic \textbf{50} (1990), no.~3, 207--254.

\bibitem{GH}
Fred Galvin and Andr\'as Hajnal,
\emph{Inequalities for cardinal powers},
Ann. of Math. (2) \textbf{101} (1975), no.~3, 491--498.

\bibitem{Gilton}
Thomas Gilton,
\emph{PCF theory and the Tukey spectrum},
Fund. Math. \textbf{265} (2024), no.~1, 15--33.

\bibitem{Jech92}
Thomas Jech,
\emph{Singular cardinal problem: Shelah's theorem on $2^{\aleph_\omega}$},
Bull. London Math. Soc. \textbf{24} (1992), no.~2, 127--139.

\bibitem{Jech}
Thomas Jech,
\emph{Set theory}, The third millennium edition, revised and expanded,
Springer Monographs in Mathematics, Springer, Berlin, 2003.

\bibitem{Magidor}
Menachem Magidor,
\emph{On the singular cardinals problem II},
Ann. of Math. (2) \textbf{106} (1977), no.~3, 517--547.

\bibitem{Sh:68}
Saharon Shelah,
\emph{Jonsson algebras in successor cardinals},
Israel J. Math. \textbf{30} (1978), no.~1--2, 57--64.

\bibitem{Sh:b}
Saharon Shelah,
\emph{Proper forcing}, Lecture Notes in Mathematics, vol.~940,
Springer, Berlin, 1982.

\bibitem{Sh:111}
Saharon Shelah,
\emph{On power of singular cardinals},
Notre Dame J. Formal Logic \textbf{27} (1986), 263--299.

\bibitem{Sh:282}
Saharon Shelah,
\emph{Successors of singulars, cofinalities of reduced products of cardinals and productivity of chain conditions},
Israel J. Math. \textbf{62} (1988), no.~2, 213--256.

\bibitem{Sh:400a}
Saharon Shelah,
\emph{Cardinal arithmetic for skeptics},
Bull. Amer. Math. Soc. (N.S.) \textbf{26} (1992), no.~2, 197--210.

\bibitem{Sh:g}
Saharon Shelah,
\emph{Cardinal arithmetic}, Oxford Logic Guides, vol.~29,
The Clarendon Press, Oxford University Press, New York, 1994.

\bibitem{Silver}
Jack Silver,
\emph{On the singular cardinals problem},
in Proceedings of the International Congress of Mathematicians (Vancouver, 1974),
vol.~1, Canadian Mathematical Congress, Montreal, 1975, pp.~265--268.

\end{thebibliography}
\end{document}